\documentclass[11pt,reqno]{amsart}
\usepackage[T1]{fontenc}
\usepackage{lmodern,amssymb,mathtools,microtype}
\usepackage[a4paper,hmargin=28mm,vmargin=26mm]{geometry}
\usepackage[numbers,sort]{natbib}
\bibpunct{[}{]}{;}{n}{}{}
\usepackage[colorlinks,linkcolor=blue,citecolor=blue,urlcolor=blue]{hyperref}

\newtheorem{theorem}{Theorem}[subsection]

\newtheorem{lemma}[theorem]{Lemma}
\newtheorem{corollary}[theorem]{Corollary}
\theoremstyle{definition}
\newtheorem{remark}[theorem]{Remark}
\newtheorem{problem}[theorem]{Problem}
\numberwithin{equation}{section}

\newcommand{\R}{\mathbb{R}}
\newcommand{\Z}{\mathbb{Z}}
\newcommand{\cD}{\mathcal{D}}
\newcommand{\cS}{\mathcal{S}}
\newcommand{\norm}[1]{\lVert #1\rVert}
\newcommand{\jap}[1]{\langle #1\rangle}

\title[Failure of isotropic Bernstein inequalities]{Failure of isotropic Bernstein inequalities for Gaussian and rational kernels}
\author{Morten Nielsen}
\address{Department of Mathematical Sciences, Aalborg University, Thomas Manns Vej 23, DK-9220 Aalborg, Denmark}
\email{mnielsen@math.aau.dk}

\begin{document}
\begin{abstract}
Petrushev asked whether sums of $n$ dilates and translates of a Gaussian or the kernel $\Phi_N(x)=(1+|x|^2)^{-N}$ ($N>1$) satisfy a Bernstein inequality with factor $n^{s/d}$ on the critical line $1/\tau=s/d+1/p$. For $d\ge2$, $s>0$, $1<p<\infty$, and all sufficiently large $n$, each kernel admits a nonzero sum $S$ of at most $n$ fixed-width translates, with centres on an arbitrarily short line segment, for which $\norm{S}_{\dot B^s_{\tau\tau}}/\norm{S}_{L_p}\ge c\,n^{s(d+1)/(2d)}$. This disproves the proposed inequalities. The Gaussian construction uses a Hermite function times a transverse Gaussian. For $\Phi_N$, a polynomial in the longitudinal Fourier variable produces the required concentration. The Gaussian result extends to the real Hardy spaces $H_p$ for $0<p\le1$ in the Kyriazis--Petrushev formulation and yields diverging Bernstein constants on increasingly fine translation lattices.
\end{abstract}
\maketitle

\section{Introduction}\label{sec:intro}

\subsection{Background}\label{ss:background}
Nonlinear $n$-term approximation from a dictionary $\cD$ in a quasi-Banach space $X$ studies the error $\sigma_n(f,\cD)_X=\inf\{\norm{f-S}_X:S\in\cD_n\}$, where $\cD_n$ is the set of all linear combinations of at most $n$ elements of $\cD$. The classical route to a characterisation of the approximation spaces, going back to Bernstein and Jackson and developed for nonlinear approximation in the work surveyed in \cite{DeVore}, consists of a pair of inequalities with respect to a smoothness space $Y\subset X$: a Jackson inequality $\sigma_n(f,\cD)_X\le Cn^{-r}\norm{f}_Y$ and a Bernstein inequality $\norm{S}_Y\le Cn^{r}\norm{S}_X$ for $S\in\cD_n$. Together they identify the approximation spaces with real interpolation spaces between $X$ and $Y$. For wavelet bases and multiresolution spline dictionaries, both inequalities hold in the smoothness ranges supported by their generators, with $X=L_p(\R^d)$, $Y=B^s_{\tau}(L_\tau)$ on the critical line $1/\tau=s/d+1/p$ and $r=s/d$; see \cite{DeVore,Jia}. For rational functions of one variable the Bernstein inequality is the theorem of Pekarski\u\i\ \cite{Pek85,Pek88}; see also \cite{PP}.

Kyriazis and Petrushev \cite{KP} constructed unconditional bases for the homogeneous Triebel--Lizorkin and Besov spaces whose elements are linear combinations of a fixed number of dilates and translates of a single smooth and rapidly decaying function $\Phi$, for instance the Gaussian. As an application they obtained the Jackson inequality for $n$-term approximation from the dictionary of all dilates and translates of $\Phi$. Petrushev \cite[Problems~1--3, p.~154]{Pet01} asked whether the matching Bernstein inequality holds for such dictionaries when $1<p<\infty$, and singled out the kernel $(1+|x|^2)^{-N}$, $N>1$ (Problem~2), and the Gaussian (Problem~3). Kyriazis and Petrushev \cite[(5.1)]{KP} posed the question for a general generator and for $0<p<\infty$, using $H_p$ when $p\le1$. A Jackson inequality for Gaussians with free centres and widths was later given a constructive proof by Hangelbroek and Ron \cite{HR}. A closely related conjecture, for shifts of the Newtonian kernel with poles outside the unit ball, was formulated by Ivanov and Petrushev \cite{IP}. Bernstein inequalities for redundant dictionaries are known to be delicate \cite{GN}, and positive results for lattice dictionaries use refinability or a reduction to it \cite{Jia,BGN}.

\subsection{The results}\label{ss:result}
In every dimension $d\ge2$, the proposed Bernstein inequality fails for both kernels when $1<p<\infty$. For the Gaussian it also fails in the Hardy range $0<p\le1$. Let $G(x)=e^{-|x|^2}$ and let $\cD_n(G)$ consist of linear combinations of at most $n$ functions $G(a\,\cdot+b)$ with $a\in\R\setminus\{0\}$ and $b\in\R^d$. Write $X_p=L_p(\R^d)$ for $1<p<\infty$ and $X_p=H_p(\R^d)$, the real Hardy space, for $0<p\le1$.

\begin{theorem}\label{thm:main}
Let $d\ge1$, $s>0$, $0<p<\infty$ and $1/\tau=s/d+1/p$. There are $n_0=n_0(d,p)$ and $c>0$, depending only on $d,s,p$ and the function $\phi$ in the Besov quasi-norm \eqref{eq:besov}, such that for every $n\ge n_0$,
\begin{equation}\label{eq:main}
 \sup_{0\ne S\in\cD_n(G)\cap X_p}
 \frac{\norm{S}_{\dot B^s_{\tau\tau}(\R^d)}}{\norm{S}_{X_p}}
 \ge c\,n^{s(d+1)/(2d)} .
\end{equation}
The lower bound holds for real linear combinations of translates with centres in an arbitrarily short line segment. For $p>1$ it holds for every $n\ge1$, with a suitable $c$. For $d\ge2$, the best constant multiplying $n^{s/d}$ therefore grows at least as $n^{s(d-1)/(2d)}$.
\end{theorem}

For $d\ge2$ this answers \cite[Problem~3]{Pet01} and, for the Gaussian, \cite[(5.1)]{KP} in the negative; Remark~\ref{rem:petrushev} relates the Besov seminorm of \cite{Pet01} to \eqref{eq:besov}. In dimension one the lower bound is $c\,n^s$, and the matching Gaussian upper bound remains open. For $1<p<\infty$, separated Gaussian translates already require the factor $n^{s/d}$ in every dimension (Remark~\ref{rem:d1}).

A sum of $m+1$ coalescing translates can approximate a polynomial of degree $m$ in $x_1$ times $G(x)$. We choose the polynomial so that the limit is $h_m(\sqrt2\,x_1)e^{-|x'|^2}$, a Hermite function in one variable times a transverse Gaussian. A fixed proportion of its Fourier energy lies at frequencies $|\xi_1|\asymp\sqrt m$, while the transverse Gaussian has fixed width. This concentration supplies the lower Besov estimate for all $s>0$. For $p>2$ one derivative suffices to control the height of the profile. For $p\le1$ the order of differentiation depends on $p$ and $d$. Taking the corresponding finite difference ensures that each approximant belongs to $H_p$.

Petrushev's corresponding question for rational functions is \cite[Problem~2, p.~154]{Pet01}. Write $\Phi_N(x)=(1+|x|^2)^{-N}$, and define $\cD_n(\Phi_N)$ by replacing $G$ with $\Phi_N$ in the dictionary above. The proof covers real $N>1$, including every integer $N>1$ of the rational family.

\begin{theorem}\label{thm:rational}
Let $d\ge2$, $N>1$, $s>0$, $1<p<\infty$ and $1/\tau=s/d+1/p$. For all sufficiently large $n$,
\begin{equation}\label{eq:rational}
 \sup_{0\ne S\in\cD_n(\Phi_N)\cap L_p(\R^d)}
 \frac{\norm{S}_{\dot B^s_{\tau\tau}(\R^d)}}{\norm{S}_{L_p(\R^d)}}
 \ge c\,n^{s(d+1)/(2d)},
\end{equation}
where $c>0$ depends only on $d,N,s,p$ and $\phi$. For every $\varepsilon>0$ the lower bound holds for a nonzero sum $S\in L_p\cap\dot B^s_{\tau\tau}$ of at most $n$ fixed-width translates with real coefficients and centres on one equally spaced grid in $[0,\varepsilon]e_1$.
\end{theorem}

Individual translates of $\Phi_N$ belong to $L_p$ precisely when $2Np>d$. The finite differences in the proof give sufficient decay for their sums to belong to $L_p$ throughout the stated range.

For $\Phi_N$ the profile is built on the Fourier side. Derivatives along a line multiply $\widehat{\Phi}_N$ by polynomials in the longitudinal frequency. We choose a polynomial of degree at most $2m$ so that a fixed proportion of the Fourier $L_2$ mass of the resulting profile lies in a region of bounded longitudinal width near $\xi_1=m$ and transverse radius comparable to $\sqrt m$. This region has volume comparable to $m^{(d-1)/2}$. The profile is a limit of sums of $2m+1$ translates.

Section~\ref{sec:prelim} recalls the problem and gives the Hermite estimates. Section~\ref{sec:proof} proves the Gaussian theorem, including the Hardy estimate and the passage to finite sums. Section~\ref{sec:collinear} proves Theorem~\ref{thm:rational} by polynomial approximation in the Fourier variable along the line. Remark~\ref{rem:circle} sketches an alternative construction on a shrinking circle. Section~\ref{sec:remarks} discusses separated translates, one dimension, lattice dictionaries and the remaining questions.

\section{Preliminaries}\label{sec:prelim}

We recall the problem in \S\ref{ss:problem} and collect the facts on Hermite functions in \S\ref{ss:hermite}. Constants may depend on $d,p,s$, the cutoff in the Besov quasi-norm and fixed orders of differentiation. The constants in the norm estimates for the profiles are independent of their Hermite degree.

\subsection{The problem of Kyriazis and Petrushev}\label{ss:problem}
Fix $\phi\in\cS(\R^d)$ with $\operatorname{supp}\widehat\phi\subset\{\frac12\le|\xi|\le2\}$ and $|\widehat\phi(\xi)|\ge c>0$ for $\frac35\le|\xi|\le\frac53$, and let $\phi_\nu=2^{\nu d}\phi(2^\nu\cdot)$, $\nu\in\Z$. For $s\in\R$ and $0<\tau<\infty$ the homogeneous Besov quasi-norm is
\begin{equation}\label{eq:besov}
\norm{f}_{\dot B^s_{\tau\tau}}=\Bigl(\sum_{\nu\in\Z}\bigl(2^{\nu s}\norm{\phi_\nu*f}_{L_\tau(\R^d)}\bigr)^\tau\Bigr)^{1/\tau},
\end{equation}
as in \cite[(6.2)]{KP}. For a function $\Phi$ on $\R^d$ we use the dictionary of \cite[\S5]{KP} with nonzero dilation parameters,
\[
\cD(\Phi)=\{\Phi(a\cdot+b):a\in\R\setminus\{0\},\ b\in\R^d\},\qquad
\cD_n(\Phi)=\Bigl\{\sum_{j=1}^na_j\Phi_j:\ a_j\in\mathbb C,\ \Phi_j\in\cD(\Phi)\Bigr\},
\]
with the Gaussian $\Phi=G$ and $\Phi=(1+|\cdot|^2)^{-N}$ as the cases of main interest. Approximation is measured in $X_p$ as defined above, and $\norm{\cdot}_p$ in \eqref{eq:KP} denotes the corresponding quasi-norm.

Fix $s>0$, $0<p<\infty$ and $1/\tau=s/d+1/p$. The Jackson estimate in \cite[Corollary~5.1]{KP} assumes the generator conditions C1--C2 of \cite[\S4]{KP}. These require a family of scalar multiples $\Psi_k$ of dictionary elements, $k\ge1$, with $\Psi_k\in C^{r+1}(\R^d)$ and
\[
 \int_{\R^d}\Psi_k(x)\,dx=1,\qquad
 |\partial^\alpha\Psi_k(x)|\le C\,k^{d+\mu|\alpha|}(1+k|x|)^{-M'}
 \quad (|\alpha|\le r+1),
\]
for some $C,\mu>0$ independent of $k$. For \cite[Theorem~4.2]{KP} to give a common unconditional basis for $X_p$ and $\dot B^s_{\tau\tau}$, it suffices to take an integer $r>\max\{s,d(1/p-1)\}$ and $M'>\max\{d+r,d/\min(1,\tau)\}$. The normalized dilates of the Gaussian satisfy these bounds for every such choice. For $\Phi_N$, the choice $2N>M'$ suffices. Under these hypotheses the Jackson estimate is
\[
 \sigma_n(f,\cD(\Phi))_p\le Cn^{-s/d}\norm{f}_{\dot B^s_{\tau\tau}},
 \qquad f\in\dot B^s_{\tau\tau}.
\]
Kyriazis and Petrushev then ask whether, for a given $\Phi$,
\begin{equation}\label{eq:KP}
\norm{S}_{\dot B^s_{\tau\tau}}\le C\,n^{s/d}\,\norm{S}_p,\qquad S\in\cD_n(\Phi),
\end{equation}
as in \cite[(5.1)]{KP}. For $d=1$ and $1<p<\infty$, they consider the rational generator $\Phi(x)=(1+x^2)^{-N}$ with a sufficiently large fixed integer $N$. In this case they observe that their Theorem~5.1 and the inverse estimate of Pekarski\u\i\ give the characterisation of the approximation spaces. Theorem~\ref{thm:main} gives failure of \eqref{eq:KP} for $\Phi=G$ throughout the stated parameter range when $d\ge2$, and Theorem~\ref{thm:rational} gives failure for $\Phi=\Phi_N$, $N>1$, when $d\ge2$ and $1<p<\infty$.

\begin{remark}\label{rem:petrushev}
Petrushev \cite{Pet01} states the inequality for $1<p<\infty$ in terms of the Besov seminorm. Following DeVore \cite[\S4.5]{DeVore}, we express this seminorm through moduli of smoothness. For an integer $k>s$, put
\[
 |S|_{B^s_\tau(L_\tau)}=\Bigl(\int_0^\infty\bigl(t^{-s}\omega_k(S,t)_\tau\bigr)^\tau\,\frac{dt}{t}\Bigr)^{1/\tau},\qquad
 \omega_k(S,t)_\tau=\sup_{|h|\le t}\norm{\Delta_h^kS}_{L_\tau}.
\]
Our lower bounds hold for this seminorm as well. On the critical line with $p>1$ one has $s>\max\{0,d(1/\tau-1)\}$, and in this range the characterisation of Besov spaces by differences \cite[Theorem~2.5.12]{Triebel}, together with the independence of the Besov quasi-norm of the dyadic system \cite[Chapter~2]{Triebel}, gives the following estimate for every $f\in L_\tau$ with finite difference seminorm $|f|_{B^s_\tau(L_\tau)}$
\[
 2^{\nu s}\norm{\phi_\nu*f}_\tau\le C\bigl(\norm f_\tau+|f|_{B^s_\tau(L_\tau)}\bigr),\qquad \nu\ge1.
\]
For $S$ in the same class and $\nu\in\Z$, apply this estimate to $f=S(2^i\cdot)$ at index $\nu+i\ge1$. Since $\phi_{\nu+i}*[S(2^i\cdot)]=(\phi_\nu*S)(2^i\cdot)$ and $|S(2^i\cdot)|_{B^s_\tau(L_\tau)}=2^{i(s-d/\tau)}|S|_{B^s_\tau(L_\tau)}$, division by $2^{i(s-d/\tau)}$ gives $2^{\nu s}\norm{\phi_\nu*S}_\tau\le C(2^{-is}\norm S_\tau+|S|_{B^s_\tau(L_\tau)})$, and $i\to\infty$ yields
\[
 2^{\nu s}\norm{\phi_\nu*S}_\tau\le C\,|S|_{B^s_\tau(L_\tau)},\qquad \nu\in\Z.
\]
The Gaussian sums are Schwartz functions. For the finite $\Phi_N$ sums, take $m$ large enough that $(2N+m)\tau>d$. The derivative bounds in \S\ref{ss:col-finite} give $S\in L_\tau$. For $|h|\le1$, iterating the fundamental theorem of calculus and applying the same bounds gives
\[
 |\Delta_h^k S(x)|
 \lesssim_{d,k} |h|^k\max_{|\alpha|=k}\sup_{|y-x|\le k}|\partial^\alpha S(y)|
 \lesssim_{m,N,d,k} |h|^k(1+|x|)^{-2N-m-k}.
\]
The $\tau$-th power of the weight is integrable. Raising this pointwise estimate to the power $\tau$ and integrating gives $\omega_k(S,t)_\tau\lesssim_S t^k$ for $0<t\le1$, including when $\tau<1$. For $t\ge1$ the finite-difference expansion gives $\omega_k(S,t)_\tau\lesssim_{k,\tau}\norm S_\tau$, using subadditivity of the $\tau$-th power when $\tau<1$. Thus both constructions have finite difference seminorm, and each proof gives its lower bound using a single dyadic term. Hence \eqref{eq:main} and \eqref{eq:rational} hold for $1<p<\infty$ with $|S|_{B^s_\tau(L_\tau)}$ in the numerator.
\end{remark}

\begin{remark}\label{rem:finite}
If $F\in\cS$ and $v=\partial_1^K F$ for an integer $K\ge0$, then $v$ has finite critical Besov quasi-norm whenever $K+d(1-1/p)>0$. Indeed, for $\nu\le0$ differentiation of the kernel gives, for any $M>0$,
\[
 |\phi_\nu*v(x)|\le C_{F,M}2^{\nu(d+K)}(1+2^\nu|x|)^{-M}.
\]
This follows by integrating the corresponding bound for $\partial_1^K\phi_\nu(x-y)$ against $|F(y)|$, using $1+2^\nu|x|\le(1+2^\nu|x-y|)(1+|y|)$. Taking $M\tau>d$ gives $2^{\nu s}\norm{\phi_\nu*v}_\tau\lesssim 2^{\nu(K+d(1-1/p))}$. At positive scales the annular support of $\widehat\phi$ and the rapid decay of $\widehat v$ and its derivatives give arbitrarily fast decay in $\nu$, by Fourier inversion and integration by parts.
\end{remark}

\subsection{Three facts about Hermite functions}\label{ss:hermite}
Let $H_k(y)=(-1)^ke^{y^2}\frac{d^k}{dy^k}e^{-y^2}$ be the Hermite polynomials and
\[
h_k(y)=(2^kk!\sqrt\pi)^{-1/2}H_k(y)e^{-y^2/2},\qquad k=0,1,2,\dots,
\]
the Hermite functions. They form an orthonormal basis of $L_2(\R)$ and satisfy \cite[\S5.5]{Szego}
\begin{equation}\label{eq:ladder}
yh_k=\sqrt{\tfrac k2}\,h_{k-1}+\sqrt{\tfrac{k+1}2}\,h_{k+1},\qquad
h_k'=\sqrt{\tfrac k2}\,h_{k-1}-\sqrt{\tfrac{k+1}2}\,h_{k+1},\qquad
h_k''=(y^2-2k-1)h_k .
\end{equation}

\begin{lemma}[Energy]\label{l:energy}
For every $n\ge0$, $\norm{h_n'}_{L_2(\R)}^2=\norm{yh_n}_{L_2(\R)}^2=n+\frac12$.
\end{lemma}
\begin{proof}
By the first two identities in \eqref{eq:ladder} and orthonormality both squared norms equal $\frac n2+\frac{n+1}2$.
\end{proof}

\begin{lemma}[Uniform bound for the derivative]\label{l:sup}
For every even $n\ge2$,
\[
\norm{h_n'}_{L_\infty(\R)}^2\le(2n+1)\,h_n(0)^2\le\frac{\sqrt2}{\pi}\,\frac{2n+1}{\sqrt n}\le\frac{5\sqrt2}{2\pi}\,\sqrt n .
\]
\end{lemma}
\begin{proof}
Write $h=h_n$ and $E(y)=h'(y)^2+(2n+1-y^2)h(y)^2$. By the third identity in \eqref{eq:ladder},
\[
E'(y)=2h'(y)\bigl(h''(y)+(2n+1-y^2)h(y)\bigr)-2yh(y)^2=-2y\,h(y)^2 ,
\]
so $E$ is non-increasing on $[0,\infty)$. Let $y_0=\sqrt{2n+1}$. For $0\le y\le y_0$ we get $h'(y)^2\le E(y)\le E(0)$. For $y\ge y_0$ we have $(hh')'=h'^2+(y^2-2n-1)h^2\ge0$ and $hh'\to0$ at infinity, hence $hh'\le0$ on $[y_0,\infty)$, and therefore
\[
\frac{d}{dy}\,h'(y)^2=2h'(y)h''(y)=2(y^2-2n-1)\,h(y)h'(y)\le0\qquad(y\ge y_0).
\]
Thus $h'(y)^2\le h'(y_0)^2=E(y_0)\le E(0)$ for $y\ge y_0$ as well. Since $n$ is even, $h$ is even, $h'(0)=0$ and $E(0)=(2n+1)h(0)^2$. With $n=2m$, $H_{2m}(0)=(-1)^m(2m)!/m!$ gives
\[
h_n(0)^2=\frac{1}{\sqrt\pi}\binom{2m}{m}4^{-m}\le\frac1{\sqrt\pi}\,\frac1{\sqrt{\pi m}}=\frac{\sqrt2}{\pi\sqrt n},
\]
by the elementary bound $\binom{2m}m\le4^m/\sqrt{\pi m}$. The last inequality of the lemma uses $2n+1\le\frac52n$.
\end{proof}

\begin{lemma}[Size in $L_p$]\label{l:Lp}
Let $\frac23<p\le2$. There is $C_p$ such that $\norm{h_n}_{L_p(\R)}\le C_p\,n^{\frac1{2p}-\frac14}$ for all $n\ge1$.
\end{lemma}
\begin{proof}
For $p=2$ the norm is $1$. Let $p<2$, $h=h_n$ and $L=\sqrt n$. By H\"older's inequality with the exponents $\frac2p$ and $\frac2{2-p}$,
\[
\int_{|y|\le L}|h|^p\,dy\le(2L)^{1-\frac p2}\norm{h}_2^{p}=(2L)^{1-\frac p2},
\qquad
\int_{|y|>L}|h|^p\,dy\le\norm{yh}_2^{p}\Bigl(\int_{|y|>L}|y|^{-\frac{2p}{2-p}}dy\Bigr)^{1-\frac p2}.
\]
Since $\frac{2p}{2-p}>1$ for $p>\frac23$, the last integral equals $C_pL^{1-\frac{2p}{2-p}}$, and by Lemma~\ref{l:energy} the second bound is at most $C_p\,n^{\frac p2}L^{1-\frac{3p}2}=C_p\,n^{\frac12-\frac p4}$. The first bound is of the same order.
\end{proof}

\section{Proof for the Gaussian}\label{sec:proof}

The proof has three steps. In \S\ref{ss:block} we locate a fixed proportion of the Fourier energy of the Hermite profile in one dyadic block and deduce the size of that block in $L_q$. In \S\ref{ss:den} we bound the profile in $X_p$. In \S\ref{ss:coal} we pass to finite sums of translates and conclude.

\subsection{A dyadic block of the Hermite profile}\label{ss:block}
For even $m\ge2$ write $R=\sqrt m$ and $x=(x_1,x')$. Put
\begin{equation}\label{eq:fn}
 f_m(x)=h_m(\sqrt2\,x_1)e^{-|x'|^2},\qquad
 u_{m,K}=R^{-K}\partial_1^K f_m,\quad K=0,1,2,\ldots .
\end{equation}
In dimension one the transverse Gaussian is omitted. For fixed nonnegative integers $a,b$, the ladder identities \eqref{eq:ladder} give
\begin{equation}\label{eq:moments}
 \norm{y^a h_m^{(b)}}_2\le C_{a,b} R^{a+b}.
\end{equation}
Indeed, each multiplication by $y$ or differentiation changes the Hermite index by one and introduces a coefficient of order at most $C_{a,b}R$. There are at most $2^{a+b}$ terms and each Hermite function has unit $L_2$ norm.

The estimates below locate a fixed proportion of the Fourier energy in one annulus. A bound on the height of that block then gives its size in $L_q$, including $q<1$.
\begin{lemma}\label{l:block}
For each even $m\ge2$ there is an integer $j=j(m)$, depending only on $m$ and $\phi$, with $2^j\asymp R$ such that, for every fixed $K\ge0$ and $0<q<\infty$,
\begin{equation}\label{eq:block}
 \norm{\phi_j*u_{m,K}}_q\ge c_{d,K,q,\phi}\,R^{1/q-1/2}.
\end{equation}
\end{lemma}
\begin{proof}
Use the Fourier transform with phase $e^{-ix\cdot\xi}$. By the product formula for $f_m$, Lemma~\ref{l:energy}, \eqref{eq:moments} and Plancherel,
\[
 \norm{f_m}_2\asymp1,\qquad
 \int \xi_1^2|\widehat f_m|^2\asymp R^2,\qquad
 \int \xi_1^4|\widehat f_m|^2\lesssim R^4 .
\]
The contributions to the second moment from $|\xi_1|<aR$ and $|\xi_1|>bR$ are at most $Ca^2R^2$ and $Cb^{-2}R^2$, respectively. Fix $a>0$ small and $b$ large. On the intervening strip, $\xi_1^2\le b^2R^2$, so the strip carries at least a fixed positive amount of unweighted Fourier mass. By the tensor product in \eqref{eq:fn}, restricting to $|\xi'|\le1$ retains a fixed fraction. Write $\Omega_m$ for this restricted strip. It lies where $|\xi|\asymp R$. Only a bounded number of dyadic annuli meet $\Omega_m$, and $\sum_j|\widehat\phi(2^{-j}\xi)|^2$ is bounded below there by the covering condition in \S\ref{ss:problem}. Thus one $j$ satisfies
\[
  \int_{\Omega_m}|\widehat\phi(2^{-j}\xi)\widehat f_m(\xi)|^2\,d\xi\ge c.
\]
On $\Omega_m$, $|\xi_1|/R\ge a$. For the same $j$, Plancherel therefore gives $\norm{B}_2\ge c_K$ for $B=\phi_j*u_{m,K}$.

We also have $\norm{B}_1\lesssim_K R^{1/2}$ and $\norm{B}_\infty\lesssim_K R^{-1/2}$. For the first bound, Lemma~\ref{l:Lp} with $p=1$ and the integrability of the transverse Gaussian give $\norm{f_m}_1\lesssim R^{1/2}$; put all $K$ derivatives on $\phi_j$, using $\norm{\partial_1^K\phi_j}_1=2^{jK}\norm{\partial_1^K\phi}_1$. For the second, Lemma~\ref{l:sup} gives $\norm{\partial_1f_m}_\infty\lesssim R^{1/2}$. When $K\ge1$, leave one derivative on $f_m$ and put $K-1$ on the kernel. When $K=0$, the bound $\norm{h_m}_\infty^2\le2\norm{h_m}_2\norm{h'_m}_2\lesssim R$ controls the transverse derivatives as well. Since $\int\phi_j=0$,
\[
 \norm{\phi_j*f_m}_\infty
 \le \norm{\nabla f_m}_\infty\int |y|\,|\phi_j(y)|\,dy
 \lesssim R^{1/2}2^{-j}.
\]

For $q\le2$, use $\norm{B}_2^2\le\norm{B}_\infty^{2-q}\norm{B}_q^q$. For $q>2$, use $\norm{B}_2\le\norm{B}_1^\theta\norm{B}_q^{1-\theta}$ with $\theta=(q-2)/(2q-2)$. In both cases the stated power of $R$ follows.
\end{proof}

\subsection{The denominator in the Lebesgue and Hardy spaces}\label{ss:den}
For $1<p\le2$ take $K=0$. Lemma~\ref{l:Lp} gives $\norm{f_m}_p\lesssim R^{1/p-1/2}$. For $2<p<\infty$ take $K=1$. The derivative ladder identity and Lemma~\ref{l:Lp} applied to $h_{m-1}$ and $h_{m+1}$ give $\norm{u_{m,1}}_1\lesssim R^{1/2}$. Lemma~\ref{l:sup} gives $\norm{u_{m,1}}_\infty\lesssim R^{-1/2}$. Interpolating yields the same upper bound $C_p R^{1/p-1/2}$, including at $p=4$.

For $p\le1$ we need cancellation and a bound uniform in $m$. We give the Hardy estimate for a general Schwartz input so that it will apply to the approximation error as well. Use the real Hardy quasi-norm $\norm{v}_{H_p}=\norm{\sup_{t>0}|\rho_t*v|}_p$, where $\rho$ is a Gaussian of integral one and $\rho_t=t^{-d}\rho(\cdot/t)$ \cite{FS}.

\begin{lemma}\label{l:hardy}
Let $0<p\le1$, and fix an integer $K>d(1/p-1)$. Choose an integer $L$ with $2Lp/(2-p)>d$. For $R\ge1$ put $w_R(x)=(1+|x_1|/R+|x'|)^L$. Then for $F\in\cS(\R^d)$,
\begin{equation}\label{eq:hardy}
 \norm{R^{-K}\partial_1^K F}_{H_p}
 \le C R^{1/p-1/2}\sum_{\ell=0}^K R^{-\ell}\norm{w_R\partial_1^\ell F}_2 .
\end{equation}
The constant is independent of $F$ and $R$.
\end{lemma}
\begin{proof}
Choose a smooth partition of unity $(\eta_z)_{z\in\Z^d}$ by translates of a compactly supported function. Let $v_z=R^{-K}\partial_1^K(\eta_z F)$. Each $v_z$ is supported on a cube of fixed side length centred at $z$. Integration by parts gives $\int x^\alpha v_z(x)\,dx=0$ for every $|\alpha|<K$.

We first verify $\norm{v_z}_{H_p}\lesssim\norm{v_z}_2$. On a fixed enlargement of its supporting cube, the radial Gaussian maximal function is bounded in $L_2$ by the Hardy--Littlewood maximal theorem \cite[Chapter~I]{Stein}, and hence in $L_p$ there by H\"older's inequality. Outside the enlarged cube expand $\rho_t(x-y)$ in $y$ at $z$ to degree $K-1$. The moments remove the Taylor polynomial. The Schwartz bounds for $\rho$ give $\sup_{t>0}|\partial^\alpha\rho_t(u)|\lesssim |u|^{-d-K}$ for $|\alpha|=K$. Along the Taylor remainder $|u|\asymp |x-z|$, so the maximal function is bounded by $C\norm{v_z}_2 |x-z|^{-d-K}$ there. Its $p$-th power is integrable since $p(d+K)>d$.

The pieces sum to $R^{-K}\partial_1^K F$ in $\cS$. Subadditivity of the $p$-th power and the preceding estimate bound the $p$-th power of its Hardy quasi-norm by $C\sum_z\norm{v_z}_2^p$. Set $t=2p/(2-p)$. On the support of $\eta_z$, $w_R(x)\asymp w_R(z)$ uniformly for $R\ge1$. Comparison with the integral, followed by $x_1=Ry_1$, gives $\sum_z w_R(z)^{-t}\lesssim R$ because $Lt>d$. H\"older's inequality with exponents $2/p$ and $2/(2-p)$ gives
\[
 \Big(\sum_z\norm{v_z}_2^p\Big)^{1/p}
 \le \Big(\sum_z w_R(z)^{-t}\Big)^{1/t}
     \Big(\sum_z w_R(z)^2\norm{v_z}_2^2\Big)^{1/2}.
\]
Leibniz' rule, the uniform derivative bounds for the partition, and bounded overlap bound the second factor by $C\sum_{\ell=0}^K R^{-K}\norm{w_R\partial_1^\ell F}_2$. Since $R^{-K}\le R^{-\ell}$ and $1/t=1/p-1/2$, this proves \eqref{eq:hardy}.
\end{proof}

For $0<p\le1$ take $K=1+\lfloor d(1/p-1)\rfloor$ and fix $L$ as in Lemma~\ref{l:hardy}. For $F=f_m$, \eqref{eq:moments} and the transverse Gaussian give $\norm{w_R R^{-\ell}\partial_1^\ell f_m}_2\lesssim_{L,\ell}1$. Indeed, expansion of the weight requires only the longitudinal moments $(|x_1|/R)^a$, $0\le a\le L$, and fixed transverse Gaussian moments. Combining \eqref{eq:hardy} with the Lebesgue estimates above gives, in each case with the indicated choice of $K$,
\begin{equation}\label{eq:den}
 \norm{u_{m,K}}_{X_p}\le C_{d,p}R^{1/p-1/2}.
\end{equation}

\subsection{Finite sums with the required moments}\label{ss:coal}
Let $e_1$ be the first coordinate vector. Fix $m$ and the corresponding profile $f_m=P_m(x_1)G(x)$, where $P_m$ has degree $m$. Write $T_hF(x)=F(x-he_1)$, $D_h=(I-T_h)/h$, and $A_h F=\int_0^1 T_{th}F\,dt$. The fundamental theorem of calculus gives $D_h=\partial_1 A_h$. The operators commute, and for each fixed $r$, $A_h^rF\to F$ in $\cS$ as $h\downarrow0$. This follows from continuity of translations in each Schwartz seminorm, uniformly for shifts of length at most $rh$.

Since $\partial_1^\ell G=(-1)^\ell H_\ell(x_1)G$, we can write $f_m=\sum_{\ell=0}^m a_\ell\partial_1^\ell G$ with real coefficients. Define
\begin{equation}\label{eq:finite}
 V_h=\sum_{\ell=0}^m a_\ell D_h^\ell G,\qquad
 S_h=R^{-K}D_h^K V_h
     =R^{-K}\partial_1^K F_h,\qquad F_h=A_h^K V_h .
\end{equation}
Expanding $D_h^{K+\ell}$ shows that all terms use the same centres $0,he_1,\ldots,(m+K)he_1$. Thus $S_h$ uses at most $m+K+1$ translates. Also $F_h=\sum_{\ell=0}^m a_\ell\partial_1^\ell A_h^{K+\ell}G\to f_m$ in $\cS$. For $K\ge1$, the derivative representation gives $\int x^\alpha S_h(x)\,dx=0$ for $|\alpha|<K$ at every $h>0$.

It follows that $S_h\to u_{m,K}$ in $L_p$ for $p>1$. For $0<p\le1$, apply \eqref{eq:hardy} to $F_h-f_m$ with $m$ and $R$ fixed. Every weighted $L_2$ norm on the right tends to zero, so $\norm{S_h-u_{m,K}}_{H_p}\to0$. For the radial maximal quasi-norm this also gives convergence of the $p$-th powers of the norms, by subadditivity. Both $S_h$ and $u_{m,K}$ have finite critical Besov quasi-norm by Remark~\ref{rem:finite}.

\begin{proof}[Proof of Theorem~\ref{thm:main}]
Fix the block $j(m)$ from Lemma~\ref{l:block}. Convolution with the fixed $\phi_j$ preserves Schwartz convergence, hence $\phi_j*S_h\to\phi_j*u_{m,K}$ in $L_\tau$ also for $\tau<1$. The latter block has positive norm, so $u_{m,K}\ne0$ and $S_h\ne0$ for sufficiently small $h$. Keeping this block in \eqref{eq:besov} and using \eqref{eq:block} and \eqref{eq:den}, we obtain
\begin{equation}\label{eq:end}
 \liminf_{h\downarrow0}\frac{\norm{S_h}_{\dot B^s_{\tau\tau}}}{\norm{S_h}_{X_p}}
 \ge \frac{2^{js}\norm{\phi_j*u_{m,K}}_\tau}{\norm{u_{m,K}}_{X_p}}
 \gtrsim R^{s+1/\tau-1/p}=m^{s(d+1)/(2d)} .
\end{equation}
Only now choose $m$ as the largest even integer with $m+K+1\le n$. For $n\ge 2K+6$ we have $m\ge n/2$, which proves \eqref{eq:main}. Given any prescribed segment of positive length on the line, $h$ can be taken small enough to fit the centres in it, after translation. For $p>1$ a single Gaussian has finite positive quotient, so reducing the constant covers the finitely many smaller $n$ as well.
\end{proof}

\section{Collinear translates of the rational kernel}\label{sec:collinear}

\subsection{Concentration in one dyadic block}\label{ss:col-conc}
Differentiation along a line supplies only polynomials in one Fourier variable. We use such a polynomial to localise the longitudinal frequency to intervals of bounded length about $\pm m$. The radial decay of $\widehat\Phi_N$ then confines the transverse frequency to scale $\sqrt m$.

Write $\xi=(t,\zeta)\in\R\times\R^{d-1}$, $r=|\xi|$ and $w(r)=\widehat\Phi_N(\xi)$. The Gaussian integral for the Fourier transform gives
\[
 w(r)=\frac{\pi^{d/2}}{\Gamma(N)}
 \int_0^\infty u^{N-1-d/2}\exp\bigl(-u-r^2/(4u)\bigr)\,du .
\]
Indeed, this positive mixture is integrable in $\xi$ by Tonelli, and Fourier inversion of its Gaussians gives $\Gamma(N)^{-1}\int_0^\infty u^{N-1}e^{-u(1+|x|^2)}\,du=\Phi_N(x)$. This also identifies the distributional transform when $\Phi_N\notin L_1$. With $\beta=N-(d+1)/2$ we have
\begin{equation}\label{eq:col-weight}
 w(r)\lesssim r^{-d}\quad(0<r\le1),\qquad
 w(r)\asymp r^\beta e^{-r}\quad(r\ge1).
\end{equation}
The first estimate follows from $u^{-d/2}e^{-r^2/(4u)}\lesssim r^{-d}$. For the second, put $\nu=N-d/2$ and $u=(r/2)e^v$. The integral becomes a constant times $r^\nu\int_{\R}e^{-r\cosh v+\nu v}\,dv$. The inequality $\cosh v\ge1+v^2/2$ gives the upper bound by Gaussian integration. Restricting to $|v|\le r^{-1/2}$ gives the matching lower bound.

Let $m=2^j$ with $j$ a large positive integer and set $W_m=m^{(d-1)/2}$. Choose an even, nonnegative $\eta\in C_c^\infty(-a,a)$ of integral one, with $a=1/100$. Consider the Fourier profile
\[
 b_m(t)=\widehat\eta(t-m)+\widehat\eta(t+m),\qquad
 E_m(\xi)=e^m m^{-\beta}(t/m)^m w(r)b_m(t).
\]
Fix a sufficiently small $\delta>0$. On $Q_m=\{|t-m|\le\delta,\ |\zeta|\le\delta\sqrt m\}$, one has $r=m+O(1)$ and $(t/m)^m\asymp1$. Here $b_m$ is bounded below by a positive constant since $\widehat\eta(0)=1$ and $\widehat\eta$ decays rapidly. Thus $|E_m|\gtrsim1$ on a set of volume comparable to $W_m$ where $|\widehat\phi(2^{-j}\xi)|\gtrsim1$.

For $q=1,2$ we claim that $\norm{E_m}_q\lesssim W_m^{1/q}$. Put $\chi_m(r)=e^{m-r}(r/m)^m\le1$. On $m/2\le r\le2m$, \eqref{eq:col-weight} gives
\[
 |E_m(\xi)|\lesssim |b_m(t)|\chi_m(r)(|t|/r)^m
 \lesssim |b_m(t)| e^{-|\zeta|^2/(8m)},
\]
since $t^2/r^2=1-|\zeta|^2/r^2$. Integration gives the claim on this annulus, as $\norm{b_m}_{L_q(\R)}$ is uniformly bounded. On $1\le r\le m/2$, $\chi_m(r)\le e^{-m(\log 2-1/2)}$. On $r\ge2m$ its logarithmic derivative is at most $-1/2$, so $\chi_m(r)\le e^{-m(1-\log 2)}e^{-(r-2m)/2}$. In both ranges, integrating $(r/m)^{q\beta}\chi_m(r)^q$ against $r^{d-1}\,dr$ gives exponential decay up to a fixed power of $m$. Finally on $0<r<1$, $|E_m|\lesssim e^m m^{-m-\beta}r^{m-d}$, whose $L_1$ and $L_2$ norms tend to zero.

\subsection{Polynomial approximation}\label{ss:col-poly}
To realise this concentration by derivatives of $\Phi_N$, expand the exponential in
$b_m(t)=2\int\eta(u)\cos(mu)e^{-iut}\,du$ and set
\[
 J_m(t)=2\int\eta(u)\cos(mu)\sum_{k=0}^m\frac{(-iut)^k}{k!}\,du,\qquad
 \Pi_m(t)=e^m m^{-m-\beta}t^mJ_m(t).
\]
Both polynomials are real and even. Taylor's integral remainder on the real axis gives $|b_m(t)-J_m(t)|\le 2(a|t|)^{m+1}/(m+1)!$. To control the height of the profile as well as its Fourier mass on $Q_m$, we estimate the error on the whole frequency space. Put $\widehat \Theta_m(\xi)=\Pi_m(t)w(r)$. For $q=1,2$, \eqref{eq:col-weight}, $|t|\le r$ and polar integration give
\[
 \norm{\widehat \Theta_m-E_m}_{L_q(r\ge1)}
 \lesssim \frac{e^m a^{m+1}}{m^{m+\beta}(m+1)!}
 \left(\frac{\Gamma\big(q(2m+1+\beta)+d\big)}
 {q^{\,q(2m+1+\beta)+d}}\right)^{1/q}.
\]
Indeed, the radial integral is bounded by the integral of $r^{q(2m+1+\beta)+d-1}e^{-qr}$ over $(0,\infty)$. By Stirling's formula the displayed bound is at most $C m^C(4a)^m$. On $r<1$ the same prefactor multiplies $\norm{r^{2m+1-d}}_{L_q(r<1)}$, which is bounded for large $m$. Thus in both norms the total error tends to zero exponentially. The bounds for $E_m$ now give
\[
 \norm{\widehat \Theta_m}_1\lesssim W_m,\qquad
 \norm{\widehat \Theta_m}_2\lesssim W_m^{1/2},\qquad
 \norm{\widehat \Theta_m}_{L_2(Q_m)}\gtrsim W_m^{1/2}.
\]

\subsection{The profile in physical space}\label{ss:col-physical}
To estimate $\norm{\Theta_m}_p$ we combine the Fourier $L_1$ bound above with a uniform physical-space $L_1$ bound. The latter requires an estimate with explicit dependence on the order of differentiation. For all sufficiently large integers $k$,
\begin{equation}\label{eq:col-derivative}
 \norm{\partial_1^k\Phi_N}_1\lesssim_{d,N} k!\,k^{N-1-d/2}.
\end{equation}
Indeed, fix $x=(x_1,x')$, put $\jap{x}=(1+|x|^2)^{1/2}$ and let $z_\pm=-x_1\pm i(1+|x'|^2)^{1/2}$. These are the zeros of $g(z)=1+|x'|^2+(x_1+z)^2$. Both have modulus $\jap{x}$, and their separation is at least two. On $|z|<\jap{x}$ choose the analytic branch of $g^{-N}$ which equals $\Phi_N(x)$ at zero. Since at least one of $|z-z_+|$ and $|z-z_-|$ is at least one,
\[
 |g(z)^{-N}|\le |z-z_+|^{-N}+|z-z_-|^{-N}.
\]
On the Cauchy circle of radius $\rho=\jap{x}(1-1/k)$ the angular mean of each term is bounded by
\[
 C \jap{x}^{-N}\int_{-\pi}^{\pi}(k^{-1}+|\theta|)^{-N}\,d\theta
 \lesssim_N \jap{x}^{-N}k^{N-1}.
\]
Here $|1-(1-1/k)e^{i\theta}|\asymp k^{-1}+|\theta|$ for $|\theta|\le\pi$, $k\ge2$, and the integral uses $N>1$. Cauchy's formula and $\rho^{-k}\lesssim \jap{x}^{-k}$ give $|\partial_1^k\Phi_N(x)|\lesssim_N k!\,k^{N-1}\jap{x}^{-k-N}$. The beta integral gives
\[
 \int_{\R^d} \jap{x}^{-k-N}\,dx
 =\pi^{d/2}\frac{\Gamma((k+N-d)/2)}{\Gamma((k+N)/2)}
 \asymp_{d,N} k^{-d/2},
\]
which proves \eqref{eq:col-derivative}.

Put $\lambda_m=e^m m^{-m-\beta}$ and $g_m=i^{-m}\lambda_m\partial_1^m\Phi_N$, so that $\widehat g_m(\xi)=\lambda_m t^m w(r)$. With $\gamma=N-1-d/2=\beta-1/2$, Stirling's formula gives $\lambda_m m!\,m^\gamma\asymp1$. Thus \eqref{eq:col-derivative} yields $\norm{g_m}_1\lesssim1$. Write $d\mu_m(u)=2\eta(u)\cos(mu)\,du$, a signed measure of total variation at most two supported in $[-a,a]$. By the definitions of $b_m$ and $J_m$,
\[
 \mathcal F^{-1}E_m=\int T_u g_m\,d\mu_m(u),\qquad
 \Theta_m=\int\sum_{\ell=0}^m\frac{(-u)^\ell}{\ell!}\partial_1^\ell g_m\,d\mu_m(u),
\]
where $T_u g(x)=g(x-ue_1)$. The first function has $L_1$ norm at most $2\norm{g_m}_1$. For the second, Taylor's integral remainder for $T_u g_m$ averages translates of $\partial_1^{m+1}g_m$ with weight $(-u)^{m+1}(1-v)^m/m!$, $0\le v\le1$. Translation invariance of $L_1$ and \eqref{eq:col-derivative} give
\[
 \begin{aligned}
 \norm{\Theta_m-\mathcal F^{-1}E_m}_1
 &\le \frac{2a^{m+1}\lambda_m}{(m+1)!}\norm{\partial_1^{2m+1}\Phi_N}_1\\
 &\lesssim a^{m+1}\binom{2m+1}{m}
       \lambda_m m!\,(2m+1)^\gamma
 \lesssim a^{m+1}4^m .
 \end{aligned}
\]
Since $4a<1$, this proves $\norm{\Theta_m}_1\lesssim1$. Fourier inversion gives $\norm{\Theta_m}_\infty\lesssim W_m$, and hence $\norm{\Theta_m}_p\lesssim W_m^{1-1/p}$.

Set $U_m=\phi_j*\Theta_m$ with $2^j=m$. The kernel has $\norm{\phi_j}_1=\norm{\phi}_1$, so $\norm{U_m}_1\lesssim1$ and $\norm{U_m}_\infty\lesssim W_m$. Plancherel and the Fourier mass on $Q_m$ give $\norm{U_m}_2^2\gtrsim W_m$. For fixed $\delta_0>0$ let $B_m=\{x:|U_m(x)|\ge\delta_0 W_m\}$. The squared $L_2$ mass outside $B_m$ is at most $\delta_0 W_m\norm{U_m}_1$. Choosing $\delta_0$ sufficiently small leaves at least $cW_m$ on $B_m$, and the supremum bound then gives $|B_m|\gtrsim W_m^{-1}$. Integrating over $B_m$ yields $\norm{U_m}_\tau\gtrsim W_m^{1-1/\tau}$ for every $0<\tau<\infty$. On the critical line we obtain
\begin{equation}\label{eq:col-quotient}
 \frac{2^{js}\norm{\phi_j*\Theta_m}_\tau}{\norm{\Theta_m}_p}
 \gtrsim m^s W_m^{1/p-1/\tau}=m^{s(d+1)/(2d)} .
\end{equation}

\subsection{Finite translates on one grid}\label{ss:col-finite}
\begin{proof}[Proof of Theorem~\ref{thm:rational}]
The factor $t^m$ ensures that every derivative in the construction has order at least $m$. Since $\Pi_m$ is even with real coefficients and degree at most $2m$, write $\Pi_m(t)=\sum_{k=m}^{2m}c_{m,k}(it)^k$ with $c_{m,k}\in\R$. Inverting the Fourier transform, then using the differences from \S\ref{ss:coal}, gives
\[
 \Theta_m=\sum_{k=m}^{2m}c_{m,k}\partial_1^k\Phi_N,\qquad
 S_{m,h}=\sum_{k=m}^{2m}c_{m,k}D_h^k\Phi_N .
\]
Expansion of $(I-T_h)^k$ uses only the centres $0,he_1,\ldots,2mh e_1$ for the entire sum. To control its tails, fix $m$ and take $0<2mh\le1$. The identity $D_h^k=A_h^k\partial_1^k$ expresses each difference as an average of the corresponding derivative shifted by at most $kh$. Direct differentiation gives $|\partial^\gamma\Phi_N(x)|\lesssim_{N,\gamma}(1+|x|)^{-2N-|\gamma|}$. Applying this estimate and the mean value theorem to the translated derivatives gives, for every multi-index $\alpha$,
\[
 \begin{aligned}
 |\partial^\alpha \Theta_m(x)|&\lesssim_{m,N,\alpha}(1+|x|)^{-2N-m-|\alpha|},\\
 |\partial^\alpha(S_{m,h}-\Theta_m)(x)|
 &\lesssim_{m,N,\alpha}h(1+|x|)^{-2N-m-1-|\alpha|}.
 \end{aligned}
\]
Choose $M>d/\tau$ and an integer $L$ with $2L>s$. For smooth $F$ set
\[
 H(F)=\max_{|\alpha|\le 2L}\sup_x (1+|x|)^{M+d+1}|\partial^\alpha F(x)|.
\]
For $\nu\le0$, the kernel estimate in Remark~\ref{rem:finite} with $K=0$ gives
$|\phi_\nu*F(x)|\lesssim H(F)2^{\nu d}(1+2^\nu|x|)^{-M}$, since $\int(1+|y|)^M|F(y)|\,dy\lesssim H(F)$. For $\nu>0$, write $\phi_\nu*F=2^{-2L\nu}\psi_\nu*(-\Delta)^L F$ with $\widehat\psi(\xi)=|\xi|^{-2L}\widehat\phi(\xi)$. The weighted $L_1$ norms $\int(1+|y|)^M|\psi_\nu(y)|\,dy$ are uniformly bounded, hence $|\phi_\nu*F(x)|\lesssim H(F)2^{-2L\nu}(1+|x|)^{-M}$. On taking $L_\tau$ quasi-norms and multiplying by $2^{\nu s}$, the two bounds are summable to the power $\tau$. Their exponents in $2^\nu$ are $d(1-1/p)>0$ at low frequencies and $s-2L<0$ at high frequencies. Thus $\norm{F}_{\dot B^s_{\tau\tau}}\lesssim H(F)$.

For $2N+m>M+d+1$ the derivative bounds above give $H(\Theta_m)<\infty$ and $H(S_{m,h}-\Theta_m)=O_m(h)$. They also give convergence in $L_p$. Thus the finite sums converge to $\Theta_m$ in $L_p\cap\dot B^s_{\tau\tau}$, including when $\tau<1$.

For each sufficiently large $n$, take the largest dyadic $m\le(n-1)/2$. Then $2m+1\le n$ and $m\asymp n$. For this fixed $m$, $2^{js}\norm{\phi_j*S_{m,h}}_\tau/\norm{S_{m,h}}_p$ tends to the left-hand side of \eqref{eq:col-quotient}, since $\norm{\Theta_m}_p>0$. Taking $h$ sufficiently small retains half its lower bound and ensures $2mh\le\varepsilon$.
\end{proof}

\begin{remark}\label{rem:circle}
Alternating coefficients on a shrinking circle give another geometry for \eqref{eq:rational}. We only sketch the argument; the norm and derivative estimates for $v_m$ below are stated without proof. Take the $2m$ vertices $h\omega_\ell$ of a regular polygon in the first coordinate plane, with angles $\pi\ell/m$, $0\le\ell<2m$. In the Taylor expansion of $\sum_\ell(-1)^\ell\Phi_N(x-h\omega_\ell)$ the signed sum annihilates all angular frequencies except those congruent to $m$ modulo $2m$. After division by $h^m$, the limit is a nonzero multiple of
\[
 v_m(x)=\Phi_N(x)\operatorname{Re}\!\left[\left(\frac{2(x_1+ix_2)}{1+|x|^2}\right)^m\right] ,
\]
since the surviving derivatives of order $m$ are $(\partial_1\pm i\partial_2)^m\Phi_N$. For fixed sufficiently large $m$, the differentiated Taylor remainder is $O_m(h)$ in the weighted norm $H$ used above, giving convergence in both spaces.

Writing $\rho=|x_1+ix_2|$ and $b=2\rho/(1+|x|^2)$ gives $1-b=((\rho-1)^2+\sum_{i=3}^d x_i^2)/(1+|x|^2)$. Thus $b^m$ concentrates in a tube of width $m^{-1/2}$ about the unit circle. A beta integral in cylindrical coordinates gives $\norm{v_m}_q^q\asymp V_m=m^{-(d-1)/2}$ for each fixed $0<q<\infty$ and large $m$. Angular differentiation on the tube gives $\norm{\nabla v_m}_2^2\gtrsim m^2V_m$, while two derivatives give $|\Delta v_m|\lesssim m^2\Phi_N b^{m-2}$ and hence $\norm{\Delta v_m}_2^2\lesssim m^4V_m$.

For $0<a<1<B$, Plancherel gives
\[
 \int_{\{|\xi|<am\}\cup\{|\xi|>Bm\}} |\xi|^2|\widehat v_m(\xi)|^2\,d\xi
 \lesssim (am)^2\norm{v_m}_2^2+(Bm)^{-2}\norm{\Delta v_m}_2^2
 \lesssim (a^2+B^{-2})m^2V_m .
\]
The full second moment is $\gtrsim m^2V_m$ by the gradient bound. Fixing $a$ small and $B$ large, then dividing the remaining moment by $(Bm)^2$, gives $\int_{am\le|\xi|\le Bm}|\widehat v_m(\xi)|^2\,d\xi\gtrsim V_m$. Only a bounded number of dyadic supports meet this annulus, so the covering condition in \S\ref{ss:problem} gives a block $U=\phi_j*v_m$ with $2^j\asymp m$ and $\norm U_2^2\gtrsim V_m$. Since $\norm U_1\lesssim V_m$ and $\norm U_\infty\lesssim1$, the level-set estimate of \S\ref{ss:col-physical} gives $\norm U_\tau\gtrsim V_m^{1/\tau}$. The resulting quotient is at least $c\,m^sV_m^{1/\tau-1/p}=c\,m^{s(d+1)/(2d)}$, with $2m$ translates.
\end{remark}

\section{Remarks and open questions}\label{sec:remarks}

We discuss separated translates and the one-dimensional case (\S\ref{ss:d1}) and lattices of translations (\S\ref{ss:lattice}), and conclude with open questions (\S\ref{ss:open}).

\subsection{Separated translates and one variable}\label{ss:d1}
\begin{remark}\label{rem:d1}
The factor $n^{s/d}$ in \eqref{eq:KP} cannot be lowered in any dimension, as one sees by separating the translates. Let $d\ge1$, $s>0$, $1<p<\infty$ and $1/\tau=s/d+1/p$. Let $S_\Lambda=\sum_{j=1}^n G(\cdot-j\Lambda e_1)$, $\Lambda>0$, and $u=\phi*G$. The function $u$ is nonzero because $\widehat G$ is strictly positive and $\widehat\phi$ is nonzero on an annulus. For fixed $n$ and $0<q<\infty$, every $v\in L_q(\R^d)$ satisfies
\[
\lim_{\Lambda\to\infty}\Bigl\|\sum_{j=1}^n v(\cdot-j\Lambda e_1)\Bigr\|_q^q=n\norm{v}_q^q.
\]
Indeed, for compactly supported $v$ the translates have disjoint supports for large $\Lambda$. Truncation then gives the limit for general $v$, using the triangle inequality for $q\ge1$ and $\bigl||a|^q-|b|^q\bigr|\le |a-b|^q$ and subadditivity for $q<1$.

Retaining the term $\nu=0$ of \eqref{eq:besov} and applying the limit to $u$ and $G$ gives
\[
\sup_{S\in\cD_n(G)\setminus\{0\}}
\frac{\norm{S}_{\dot B^s_{\tau\tau}(\R^d)}}{\norm{S}_{L_p(\R^d)}}
\ \ge\ \lim_{\Lambda\to\infty}\frac{\norm{\phi*S_\Lambda}_{L_\tau}}{\norm{S_\Lambda}_{L_p}}
= n^{\frac1\tau-\frac1p}\,\frac{\norm{u}_{L_\tau}}{\norm{G}_{L_p}}=n^{s/d}\,\frac{\norm{u}_{L_\tau}}{\norm{G}_{L_p}} .
\]
The same argument applies to $\Phi_N$ when $2Np>d$. In dimension one this is the lower bound $c\,n^s$ of Theorem~\ref{thm:main} in the Lebesgue range, obtained without coalescence; Theorem~\ref{thm:main} adds the range $0<p\le1$ and the restriction to centres in a short segment. The matching upper bound for the one-dimensional Gaussian dictionary remains open.
\end{remark}

\subsection{Lattices of translations}\label{ss:lattice}
Bernstein inequalities are known for certain dictionaries with translations on a lattice \cite{Jia,BGN}. We examine how the constant in \eqref{eq:KP} depends on the density of a Gaussian translation lattice. For a positive integer $\kappa$ let
\[
\cD^{(\kappa)}=\{G(2^k\cdot-j/\kappa):k\in\Z,\ j\in\Z^d\}
\]
and let $\cD^{(\kappa)}_n$ be the set of linear combinations of at most $n$ of its elements.

\begin{corollary}\label{cor:lattice}
Let $d\ge2$, $s>0$, $0<p<\infty$ and $1/\tau=s/d+1/p$. Let $C_\kappa$ be the least constant in $\norm{S}_{\dot B^s_{\tau\tau}}\le C_\kappa n^{s/d}\norm{S}_{X_p}$ for all $n\ge1$ and $S\in\cD_n^{(\kappa)}\cap X_p$, with $C_\kappa=\infty$ if there is no finite constant. Then $C_\kappa\to\infty$ as $\kappa\to\infty$.
\end{corollary}
\begin{proof}
Fix even $m\ge2$ and the order $K$ selected in \S\ref{ss:den}; as in Section~\ref{sec:proof}, $R=\sqrt m$ in \eqref{eq:finite}. The sums in \eqref{eq:finite} with $h=1/\kappa$ use at most $m+K+1$ translates at lattice scale $k=0$. Along this sequence \eqref{eq:end} gives
\[
 \liminf_{\kappa\to\infty} C_\kappa\ge c\,m^{s(d+1)/(2d)}(m+K+1)^{-s/d}.
\]
As $m\to\infty$ the right-hand side diverges for $d\ge2$.
\end{proof}

Whether $C_\kappa$ is finite for each fixed $\kappa$ remains open.

\subsection{Open questions}\label{ss:open}
\begin{problem}\label{p:open}
\textup{(a)} Is $n^{s\frac{d+1}{2d}}$ the correct order of the supremum in \eqref{eq:main} restricted to sums of $n$ translates of one Gaussian in $\R^d$, $d\ge2$? What is the order when dilations are allowed?

\textup{(b)} Is the power $s(d+1)/(2d)$ in Theorem~\ref{thm:rational} optimal for translates of $\Phi_N$? What is the optimal power for the full dictionary $\cD_n(\Phi_N)$?

\textup{(c)} Does \eqref{eq:KP} hold for the Gaussian when $d=1$? Theorem~\ref{thm:main} gives the matching lower bound for every $s>0$ and $0<p<\infty$.

\textup{(d)} For $d\ge2$ and the lattice dictionary $\cD^{(\kappa)}$: is $C_\kappa$ finite, and how does it grow with $\kappa$? Is there a smoothness scale adapted to the anisotropy created by coalescence for which a Bernstein inequality holds with free centres?
\end{problem}
\section*{Acknowledgment}
Claude Fable 5.2 was used under the author's direction in developing the
counterexamples. AI tools also assisted with
proof review and editing.


\begin{thebibliography}{99}
\bibitem{BGN} L.~Borup, R.~Gribonval, M.~Nielsen, Bi-framelet systems with few vanishing moments characterize Besov spaces, \emph{Appl. Comput. Harmon. Anal.} \textbf{17} (2004), 3--28.
\bibitem{DeVore} R.~A.~DeVore, Nonlinear approximation, \emph{Acta Numer.} \textbf{7} (1998), 51--150.
\bibitem{FS} C.~Fefferman, E.~M.~Stein, $H^p$ spaces of several variables, \emph{Acta Math.} \textbf{129} (1972), 137--193.
\bibitem{GN} R.~Gribonval, M.~Nielsen, On a problem of Gr\"ochenig about nonlinear approximation with localized frames, \emph{J. Fourier Anal. Appl.} \textbf{10} (2004), 433--437.
\bibitem{HR} T.~Hangelbroek, A.~Ron, Nonlinear approximation using Gaussian kernels, \emph{J. Funct. Anal.} \textbf{259} (2010), 203--219.
\bibitem{IP} K.~G.~Ivanov, P.~Petrushev, Nonlinear $n$-term approximation of harmonic functions from shifts of the Newtonian kernel, \emph{Trans. Amer. Math. Soc.} \textbf{373} (2020), 3117--3176.
\bibitem{Jia} R.-Q.~Jia, A Bernstein-type inequality associated with wavelet decomposition, \emph{Constr. Approx.} \textbf{9} (1993), 299--318.
\bibitem{KP} G.~Kyriazis, P.~Petrushev, New bases for Triebel--Lizorkin and Besov spaces, \emph{Trans. Amer. Math. Soc.} \textbf{354} (2002), 749--776.
\bibitem{Pek85} A.~A.~Pekarski\u\i, Inequalities of Bernstein type for derivatives of rational functions, and inverse theorems of rational approximation, \emph{Math. USSR Sb.} \textbf{52} (1985), 557--574.
\bibitem{Pek88} A.~A.~Pekarski\u\i, Chebyshev rational approximation in a disk, on a circle, and on a segment, \emph{Math. USSR Sb.} \textbf{61} (1988), 87--102.
\bibitem{Pet01} P.~Petrushev, Nonlinear approximation from dictionaries: Some open problems: Research Problems 2001-1, \emph{Constr. Approx.} \textbf{17} (2001), 153--155. \href{https://doi.org/10.1007/s003650010026}{doi:10.1007/s003650010026}.
\bibitem{PP} P.~P.~Petrushev, V.~A.~Popov, \emph{Rational approximation of real functions}, Cambridge University Press, Cambridge, 1987.
\bibitem{Stein} E.~M.~Stein, \emph{Singular integrals and differentiability properties of functions}, Princeton University Press, Princeton, NJ, 1970.
\bibitem{Szego} G.~Szeg\H{o}, \emph{Orthogonal polynomials}, 4th ed., American Mathematical Society Colloquium Publications \textbf{23}, American Mathematical Society, Providence, RI, 1975.
\bibitem{Triebel} H.~Triebel, \emph{Theory of function spaces}, Birkh\"auser, Basel, 1983.
\end{thebibliography}
\end{document}